\documentclass[notitlepage]{amsart}

\usepackage[dvipsnames]{xcolor}
\usepackage{xcolor} 
\usepackage[colorlinks=true, linkcolor=blue, citecolor=red, urlcolor=blue]{hyperref}

\usepackage{amsmath,amssymb,amsthm,amsfonts,enumerate,tikz,bm}
\usepackage{mathrsfs}
\usetikzlibrary{matrix,arrows,positioning,calc}
\usepackage[all]{xy}
\usepackage{url}
\numberwithin{equation}{section}
\usepackage{graphicx}
\usepackage[T1]{fontenc}
\usepackage{textcomp}
\usepackage{palatino,helvet}

\usepackage{footmisc}
\usepackage{float}
\usepackage{caption}

\newtheorem{pro}{Proposition}[section]
\newtheorem{teo}[pro]{Theorem}

\newtheorem{lem}[pro]{Lemma}

\newtheorem{rk}[pro]{Remark}

\newcommand{\Ext}{\mathrm{Ext}}

\newcommand{\Hom}{\mathrm{Hom}}

\newcommand{\X}{\mathcal{X}}
\newcommand{\Y}{\mathcal{Y}}

\newcommand{\op}{\mathrm{op}}

\newcommand{\Proj}{\mathrm{P}}

\newcommand{\Inj}{\mathcal{I}}

\newcommand{\Rep}{\mathrm{Rep}}

\newcommand{\resdim}{\mathrm{resdim}}

\newcommand{\Modu}{\mathrm{Mod}}
\newcommand{\Ker}{\mathrm{Ker}}

\newcommand{\GF}{\mathrm{GF}}
\newcommand{\Flat}{\mathrm{Flat}}

\newcommand{\Gfd}{\mathrm{Gfd}}

\newcommand{\Coker}{\mathrm{CoKer}}

\usepackage{latexsym,amssymb,amscd} 
\usepackage{amsmath}
\usepackage[all]{xypic}
\usepackage{amsthm}

\newcommand{\ortogonal}{\bot}
\newcommand{\gorro}{\wedge}

\begin{document}
\title[Gorenstein flat model structures of left rooted quivers]{Gorenstein flat model structures of left rooted quivers}

\author{V\'ictor Becerril}
\address[V. Becerril]{Centro de Ciencias Matem\'aticas. Universidad Nacional Aut\'onoma de M\'exico. 
 CP58089. Morelia, Michoac\'an, M\'EXICO}
\email{victorbecerril@matmor.unam.mx}
\begin{abstract} 
Given a left-rooted quiver $Q$ and an associative ring $R$ with identity, we construct a hereditary abelian model structure on the category $\mathrm{Rep} (Q, R)$, where the class of cofibrant objects consists of $\GF (Q) ^{\gorro} _m $, the representations  with Gorenstein flat dimension less than $m$; the class of fibrant objects consists of $[\Flat (Q) ^{\gorro} _m] ^{\perp} $, the right $\Ext$-orthogonal class of the representations with flat dimension less than $m$; and class of trivial objects coincides with $\Proj \GF (Q) ^{\perp}$  the right Ext-orthogonal class of projectively coresolved Gorenstein flat representations in $\Rep (Q, R)$.   This result extends the model structure proposed by Z. Di, S. Estrada, L.  Liang and S. Odabaşı to bounded dimension.  We also present a similar structure for the class $\Proj \GF (Q) ^{\gorro} _m$.
\end{abstract}  
\maketitle

\section{Introduction} 
  Gorenstein projective $R$-modules were introduced by M. Auslander and M. Bridger with roots on one hand in commutative algebra and on the other hand in modular representation theory of finite groups.  Gorenstein homological algebra  has been developed over the last fifty years. A recent development in the introduction  of an intermediate class between the Gorenstein projective $\mathcal{GP}$ and the Gorenstein flat $R$-modules $\mathcal{GF}$, called projectively coresolved Gorenstein flat ($\mathcal{PGF}$, for short) was presented by J.  Šaroch and  J.  Št’ovíček \cite{Stovi}. This class of modules has properties that refine those Gorenstein projectives and Gorenstein flat modules;  by definition, they are both \cite[Theorem 4.4]{Stovi}. While it remains an open question whether the class $\mathcal{GP}$ is the left part of a complete cotorsion pair  for an arbitrary ring \cite{Cortes}, the classes $\mathcal{GF}$ and $\mathcal{PGF}$ are the left part of a complete and hereditary cotorsion pair over an arbitrary ring  \cite[Theorem 4.9, Corollary 4.12]{Stovi}. From the classes $\mathcal{GF}$ and $\mathcal{PGF}$, R. El Maaouy proved \cite{Rachid24} that for each $m \in \mathbb{Z}_{\geq 0}$ there exists  an hereditary Hovey triple  $$(\mathcal{GF}^{\gorro} _m, \mathcal{PGF} ^{\ortogonal}, [\mathcal{F} ^{\gorro} _m] ^{\perp} ),$$
   in the category of left $R$-modules $\Modu (R)$. 
  
  The Gorenstein concept naturally extends to other abelian categories.  For example in the Grothendieck category $\Rep (Q, R)$  of representations of  a left-rooted quiver $Q$ with values in $\Modu (R)$. Historically, the study of quiver representations has often been restricted to representations with values in the category of finite-dimensional vector spaces over a field.  This pattern  began to change with the work of E. Enochs and I. Herzog  \cite{Enochs},  and has continued to the present day  with many others by developing new techniques for constructing approximations in the category of representations by modules over quivers. One of the aims of this work is to build on this development. 
   Recently  Z. Di, S. Estrada, L. Liang and S. Odabaşı  extensively studied  the Gorenstein flat representations of quivers $\GF (Q)$ and the projectively Gorenstein flat representations of quivers $\Proj \GF (Q)$ in the category $\Rep (Q, R)$ in \cite{Estrada21}. They prove that for a left- rooted quiver $Q$ \cite[Theorem C]{Estrada21}, there exists a hereditary Hovey triple given by 
  $$(\GF (Q), \Proj \GF (Q) ^{\perp}, \Flat (Q) ^{\perp}). $$
  Although the aforementioned result may be seen  as a consequence of a more general situation, since  it is an application of   \cite[Theorem B]{Estrada21}  to the Hovey triple $(\mathcal{GF}, \mathcal{PGF} ^{\ortogonal}, \mathcal{F}^{\perp})$ in $\Modu (R)$, it is not clear what the case is if $m > 0$, we mean; There is a finite dimensional Hovey triple obtained from $\GF (Q)$ and $\Proj \GF (Q)$ in $\Rep (Q, R)$?
  For now, we know  that  applying \cite[Theorem B]{Estrada21} to the Hovey triple $(\mathcal{GF}^{\gorro} _m, \mathcal{PGF} ^{\ortogonal}, [\mathcal{F} ^{\gorro} _m]^{\perp} )$ yields a Hovey triple    in $\Rep (Q, R)$
  $$(\Phi(\mathcal{GF}^{\gorro} _m), \Rep (Q, \mathcal{PGF} ^{\ortogonal}), \Rep (Q, [\mathcal{F} ^{\gorro} _m]^{\perp} )). $$ 

It has recently been proven by R. El Maaouy in \cite[Theorem 5.11 (2)]{Rachid26} that, when $Q$ is a right coherent quiver and  $R$ right coherent, then $\GF (Q) ^{\gorro} _m$ is the left part of a hereditary and complete cotorsion pair in $\Rep (Q,R)$. However, it is not clear if also there exists a finite dimensional Hovey triple where the class of cofibrant objects coincides with $\GF (Q) ^{\gorro} _m$. 

In this paper, we prove that, for an arbitrary left-rooted  quiver $Q$ and an arbitrary $R$,  the class  $\GF (Q) ^{\gorro} _m$ is the left part of an hereditary and complete cotorsion pair in $\Rep (Q, R)$ for each $m \geq 0$. Furthermore there exists a hereditary Hovey triple given by
 $$(\GF (Q) ^{\gorro} _m , \Proj \GF (Q) ^{\perp} , [ \Flat (Q) ^{\gorro} _m ] ^{\perp} ),$$
 in $\Rep (Q,R)$.  We also prove that under an additional assumption  that 
$$(\Proj \GF (Q) ^{\gorro} _m , \Proj \GF (Q) ^{\perp} , [ \mathrm{Proj} (Q) ^{\gorro} _m ] ^{\perp} )$$
is  a Hovey triple in $\Rep(Q, R)$.


\section{Preliminaries}
In what follows, $\mathbb{Z}$ will denote the set of integers, and $\mathbb{Z}_{\geq 0}$ and $\mathbb{Z}_{> 0}$ the subsets of nonnegative and positive integers. 
Since $\Rep (Q, R)$ is a  Grothendieck category, which is a special case of a abelian category, in what follows, we define the concepts that we will use within the context of an abelian category $\mathfrak{C}$, to be applied to the special category $\Rep (Q,R)$. Throughout this paper, $R$  will be an associative ring  with identity and $\Modu (R)$ denotes the abelian category of left modules over $R$.
 
Concerning functors defined on $R$-modules, $\Ext ^i _R(-,\sim)$ denotes the right $i$-th derived functor of $\Hom_R(-,\sim)$, where $i \in \mathbb{Z}_{>0}$. Extension functors can also be defined in the setting of abelian categories $\mathfrak{C}$ using the Baer-Yoneda description, where we shall use the notation $\Ext^i_{\mathfrak{C}}(M,N)$ for the group of $i$-fold extensions of $M, N \in \mathfrak{C}$. If we let $i = 0$, then $\Ext^0_{\mathfrak{C}}(M,N)$ will be regarded as the abelian group $\Hom_{\mathfrak{C}}(M,N)$ of morphisms from $M$ to $N$. 

Monomorphisms and epimorphisms in $\mathfrak{C}$ will be usually denoted by $\rightarrowtail$ and $\twoheadrightarrow$, respectively.


\subsection*{Orthogonal classes}

Let $\mathcal{X} \subseteq \mathfrak{C}$. For each $i \in \mathbb{Z}_{> 0}$, let
\[
\X^{\perp_i} := \{ N \in \mathfrak{C}: \Ext^i_{\mathfrak{C}}(-,N) |_{\X} = 0 \} \mbox{ and } \X^{\perp} := \bigcap_{i \in \mathbb{Z}_{> 0}} \X^{\perp_i}
\]
denote the $i$-th and total \emph{right orthogonal complements} of $\mathcal{X}$. Dually, we have the $i$-th and total \emph{left orthogonal complements} ${}^{\perp_i}\X$ and ${}^{\perp}\X$.


\subsection*{Relative resolution dimension}

Again, let $\mathcal{X} \subseteq \mathfrak{C}$ and $M \in \mathfrak{C}$. By an \emph{$\X$-resolution} of $M$ we mean an exact complex 
\[
\cdots \to X_n \to X_{n-1} \to \cdots \to X_1 \to X_0 \twoheadrightarrow M
\] 
where $X_i \in \X$ for every $i \in \mathbb{Z}_{\geq 0}$. The $i$-th \emph{$\X$-syzygy} in the previous resolution is the kernel of the map $X_{i-1} \to X_{i-2}$, where $X_{-1} = M$ and $X_{-2} = 0$. The \emph{$\X$-resolution dimension} of $M$, denoted  by $\resdim_{\X}(M)$, is the smallest $n \in \mathbb{Z}_{\geq 0}$ such that there is an $\X$-resolution where $X_i = 0$ for every $i > n$. If such an $n$ does not exist, we set $\resdim_{\X}(M) := \infty$. Also, we set the notations
\[
\X^{\wedge}_n := \{ M \in \mathfrak{C} \ : \ \resdim_{\mathcal{X}}(M) \leq n \} \ \ \text{ and } \ \ \X^\wedge := \bigcup_{n \in \mathbb{Z}_{\geq 0}} \X^\wedge_n.
\]
Given a class of objects $\Y \subseteq \mathfrak{C}$, we set  
\[
\resdim_{\X}(\Y) := \sup\{ \resdim_{\X}(Y) \ : \ Y \in \Y \}.
\]


\subsection*{Cotorsion pairs} 

Two classes of objects $\X, \Y \subseteq \mathfrak{C}$ form a \emph{cotorsion pair} $(\X,\Y)$ in $\mathfrak{C}$ if $\X^{\perp_1} = \Y$ and $\X = {}^{\perp_1}\Y$. A cotorsion pair $(\X,\Y)$ is \emph{left complete} if for any $C \in \mathfrak{C}$ there exists a short exact sequence $Y' \rightarrowtail X \twoheadrightarrow C$ with $X \in \mathcal{X}$ and $Y' \in \mathcal{Y}$ (in other words, every object of $\mathfrak{C}$ has a special $\X$-precover). Dually, $(\mathcal{X,Y})$ is \emph{right complete} if for any $C \in \mathfrak{C}$ there exists a short exact sequence $Y' \rightarrowtail X \twoheadrightarrow C$ with $X \in \mathcal{X}$ and $Y' \in \mathcal{Y}$ (in other words, every object of $\mathfrak{C}$ has a special $\Y$-preenvelope). A cotorsion pair that is both left and right complete is called \emph{complete}. Finally, a cotorsion pair $(\X,\Y)$ is \emph{hereditary} if $\Ext ^{i} _{\mathfrak{C}}  (X,Y) =0$ for all $X \in \X$, $Y \in \Y$ and $i > 0$.


\subsection*{Hereditary abelian model structures} 

A model structure on an abelian category $\mathfrak{C}$ is given by three distinguished classes of morphisms in $\mathfrak{C}$, called cofibrations, fibrations and weak equivalences, satisfying a series of axioms (see \cite{HoveyBook}). Following \cite{Hov02}, a model structure on $\mathfrak{C}$ is said to be \emph{abelian} if the following two conditions are satisfied:
\begin{itemize}
\item a morphism $f$ is a cofibration if, and only if, $f$ is a monomorphism and ${\rm CoKer}(f)$ is a cofibrant object; and

\item a morphism $g$ is a fibration if, and only if, $g$ is an epimorphism and ${\rm Ker}(g)$ is a fibrant object.
\end{itemize}
In this paper, we shall consider abelian model structures obtained by means of Hovey triples. Indeed, there is an appealing one-to-one correspondence between abelian model structures and cotorsion pairs, proved in \cite[Theorem. 2.2]{Hov02}. We shall only be interested in the particular case where the cotorsion pairs are hereditary. In \cite[Main Theorem. 1.2]{GillespieHereditary}, Gillespie shows that if $(\mathcal{X},\mathcal{Y}')$ and $(\mathcal{X}',\mathcal{Y})$ are hereditary and complete cotorsion pairs in $\mathfrak{C}$ such that $\mathcal{X}' \subseteq \mathcal{X}$, $\mathcal{Y}' \subseteq \mathcal{Y}$ and $\mathcal{X} \cap \mathcal{Y}' = \mathcal{X}' \cap \mathcal{Y}$, then there exists a unique thick class $\mathcal{W}$ such that $(\mathcal{X},\mathcal{W},\mathcal{Y})$ is a \emph{Hovey triple}, that is, $\mathcal{X}' = \mathcal{X} \cap \mathcal{W}$ and $\mathcal{Y}' = \mathcal{Y} \cap \mathcal{W}$. Concretely, the class $\mathcal{W}$ is given by 
\begin{align*}
\mathcal{W} & = \{ M \in \mathfrak{C} \, \text{ : } \, \text{there is a s.e.s. } M \rightarrowtail Y \twoheadrightarrow X' \, \text{ with $Y \in \Y'$ and $X' \in \X'$} \} \\
& = \{ M \in \mathfrak{C} \, \text{ : } \, \text{there is a s.e.s. } Y' \rightarrowtail X \twoheadrightarrow M \, \text{ with $X \in \X'$ and $Y' \in \Y'$} \}. 
\end{align*}
Moreover, the hereditary abelian model structure associated to this Hovey triple is described as follows:
\begin{itemize}
\item (trivial) cofibrations are given by the class of monomorphisms with cokernel in $\mathcal{X}$ (resp., in $\mathcal{X}'$),

\item (trivial) fibrations are given by the class of epimorphisms with kernel in $\mathcal{Y}$ (resp., in $\mathcal{Y}'$), and

\item weak equivalences are given by the compositions of trivial cofibrations followed by trivial fibrations. 
\end{itemize}
By \cite[Thm. 2.6 (i)]{GillespieHereditary}, the homotopy category of this model structure is equivalent to the quotient category $\mathcal{X} \cap \mathcal{Y} / \sim$ of \emph{bifibrant} (that is, fibrant and cofibrant) objects such that for every pair of morphisms $f, g \colon X \to Y$ with $X, Y \in \mathcal{X} \cap \mathcal{Y}$, one has that $f \sim g$ if, and only if, $f - g$ factors through an object in $\mathcal{X} \cap \mathcal{W} \cap \mathcal{Y}$. 

\subsection*{Gorenstein notions}
 In what follow, $Q = (Q_0 , Q_1)$ is a quiver, where $Q_0$ and $Q_1$ are the sets of all vertices and arrows in $Q$, respectively. Denote by $\Rep (Q, R)$ the category of representations of $Q$ with values in $\Modu (R)$. 
 By a \textit{representation} $X$ of $Q$ we mean a functor from $Q$ to $\Modu (R)$ which is determined by associating an object $X (i)$ in $\Modu (R)$ to each vertex $i \in Q_0$ and a morphism $X(a) : X(i) \to X(j) $ to each arrow $a : i \to j $ in $Q_1$.  
 
 Let $X, Y$ be representations of $Q$. A \textit{morphism} $f$ from $X$ to $Y$ is a natural transformation between the functors $X$  and $Y$, the collection of all these morphisms is denoted $\Hom _Q (X, Y)$. The representations of $Q$ constitute an abelian category, which is denoted $\Rep (Q, R)$. Naturally, a representation $X \in \Rep (Q,R)$ is \textit{flat} if it is a colimit of projective representations. The subcategory of all flat representations in $\Rep (Q, R)$ is denoted $\Flat (Q)$.  While the subcategory of all projective representations in $\Rep (Q,R)$ is denoted $\mathrm{Proj} (Q)$.

   Z. Di, S. Estrada, L. Liang and S. Odabaşı  introduce in \cite[Section 2]{Estrada21}  a tensor product over $\Rep (Q, R)$ denoted $E \otimes _Q - $ (with $E \in \Rep (Q^{\op}, R^{\op})$) with many nice properties and under which it is possible to develop a  variety of homological results when  $Q$ is a left rooted quiver.  We say that $Q$ is \textit{left rooted} if does not contain an infinite path of the form $\cdots \to \bullet \to \bullet $.   
  For a left rooted quiver, a representation $X \in \Rep (Q, R)$ is flat if and only if  the functor $- \otimes _Q X $ is exact. Furthermore, it is possible to define a Gorenstein flat representation 
\cite[Definition 3.2]{Estrada21} as follows. 
 A representation $X \in \Rep (Q,R)$ is called \textit{Gorenstein flat} if there is an exact sequence 
 $$ \cdots \to F_1 \to F_0 \to F_{-1} \to \cdots$$
 in $\Rep (Q,R)$, with each $F_i  \in \Flat (Q)$  for all $i \in \mathbb{Z}$, such that $X \cong \Coker (F_1 \to F_0)$  and the sequence  remains exact after applying the functor $E \otimes _Q -$, for every  injective representation $ E \in \Rep (Q ^{\op} , R ^{\op})$.  The subcategory of all Gorenstein flat representations in $\Rep (Q, R) $ is denoted $\GF (Q)$. For $Y \in \Rep (Q, R)$ we will use the notation $\Gfd _Q (Y) := \resdim _{\GF (Q)} (Y)$.
 
 Similarly, a representation $X \in \Rep (Q,R)$  is called \textit{projectively coresolved Goresntein flat} if there is an exact sequence 
 $$\cdots \to P_1 \to P_0 \to P_{-1} \to \cdots $$
 in $\Rep (Q,R)$  with each $P_i$ projective for all $i \in \mathbb{Z}$, such that $X \cong \Coker (P_1 \to P_0)$ and the sequence remains exact after applying the functor $E \otimes _Q -$ for every injective representation $E \in \Rep (Q^{\op}, R^{\op}) $. The subcategory of all projectively coresolved Gorenstein flat representations in $\Rep (Q, R)$ is denoted $\Proj \GF (Q)$.



\section{Finite dimensional Hovey triples in $\Rep (Q,R)$}
 Z. Di, S. Estrada, L. Liang and S. Odabaşı proved in \cite[Theorem C]{Estrada21} for a left rooted quiver $Q$, that $(\GF (Q), \Proj \GF (Q) ^{\perp}, \Flat (Q ) ^{\perp} )$ is an hereditary Hovey triple, in particular, this gives us the following  equalities 
$$\Flat (Q) = \GF (Q) \cap \Proj \GF (Q) ^{\perp} \mbox{ and }  \GF (Q) ^{\perp}  = \Proj \GF (Q) ^{\perp} \cap \Flat (Q ) ^{\perp}.$$
This enables us to prove our first result. 
\begin{lem}\label{Pie-inductivo}
Let $Q$   be a left rooted quiver and consider in the category $\Rep (Q, R)$ the classes   $\Proj\GF (Q)$ and  $ \GF (Q)$. Then, for $X\in  \Rep (Q,R)$ the following statements are equivalent;
\begin{itemize}
\item[(i)] $X \in \GF (Q)$,
\item[(ii)]  There is an exact  sequence   $ K \rightarrowtail L \twoheadrightarrow X $ in $\Rep (Q, R)$ which is  $\Hom _{Q} (-, \Flat(Q)  \cap \Flat(Q)^{\ortogonal})$-acyclic, with $K \in \Flat(Q)   $  and $L \in \Proj \GF (Q)$,

\item[(iii)]  $\Ext _{Q} ^1 (X, E) =0$ for all $E \in \Proj \GF (Q) ^{\ortogonal} \cap \Flat (Q)    ^{\ortogonal }$,
\item[(iv)] There is an exact sequence  $ X \rightarrowtail F \twoheadrightarrow L$ in $\Rep (Q, R)$, with $F \in \Flat (Q)$ and $L \in \Proj \GF (Q)$.
\end{itemize}
\end{lem}

\begin{proof}
The equivalence (i) $\Leftrightarrow$ (iii) follows  from the Hovey triple $(\GF (Q), \Proj \GF (Q) ^{\perp}, \Flat (Q ) ^{\perp} )$.

(i) $\Rightarrow$ (ii). Consider $X \in \GF (Q)$, since $(\Proj \GF (Q), \Proj \GF (Q) ^{\perp} )$ is a complete cotorsion pair, there is an exact sequence $\gamma:  K \rightarrowtail G \twoheadrightarrow  X $,  with $G \in \Proj \GF (Q)$ and $ K \in \Proj \GF (Q) ^{\perp}$. By definition $\Proj \GF (Q) \subseteq \GF (Q)$, then $ G, X \in \GF (Q)$ implies that $K \in  \GF (Q)$, since $\GF (Q)$ is the left part of an hereditary cotorsion pair. Therefore $K \in \GF (Q) \cap \Proj \GF (Q) ^{\perp} = \Flat (Q)$.
Now $\gamma$ is $\Hom _{Q} (-, \Flat(Q)  \cap \Flat(Q)^{\ortogonal})$-acyclic since $X \in \GF (Q)$ and the cotorsion pair $(\GF (Q),\GF (Q)^{\perp})$ is such that $\GF (Q)\cap \GF (Q)^{\perp}  =\Flat(Q)  \cap \Flat(Q)^{\ortogonal} $ from \cite[Corollary 3.10]{Estrada21}.

(ii)$\Rightarrow$ (iii).  Similar to \cite[Theorem 4.11 (2) $\Rightarrow$ (3)]{Stovi}.

(iv) $\Rightarrow$ (i).  Follows since $\GF(Q)$ is closed by kernels of epimorphisms. 

(i) $\Rightarrow$ (iv). Again, for $X \in \GF (Q)$ there exists an exact sequence $X \rightarrowtail  F \twoheadrightarrow L $ with $F \in \Proj \GF (Q) ^{\perp}$ and $L \in \Proj \GF (Q) \subseteq \GF (Q)$, then $X, L \in \GF (Q) $ implies $F \in \GF (Q)$, that is $F \in \GF (Q) \cap \Proj \GF (Q) ^{\perp} = \Flat (Q)$.
\end{proof}
J. Šaroch, J.  Št’ovíček  \cite[Section 4]{Stovi} constructed in $\Modu (R)$ a hereditary abelian model structure  from   a result similar to the previous Lemma \ref{Pie-inductivo}, where the class of cofibrant objects coincides with the Gorenstein flat $R$-modules $\mathcal{GF} $. So the strategy to prove our main result is to obtain a version of Lemma \ref{Pie-inductivo} for bounded dimension. 

\begin{rk} \label{RK1}
The above mentioned equality $\Flat (Q) = \GF (Q) \cap \Proj \GF (Q) ^{\perp}$ give us the containment $\Flat (Q) \subseteq \Proj \GF (Q) ^{\perp}$, this implies by shift dimension that $\Flat (Q) ^{\gorro} \subseteq  \Proj \GF (Q) ^{\perp}$. We will use this last containment in the following result.
\end{rk}

\begin{teo} \label{General-Gillespie}
Let $Q$   be a left rooted quiver and consider in  $\Rep (Q, R)$ the classes   $\Proj\GF (Q)$ and  $ \GF (Q)$. Then, for $X\in  \Rep (Q,R)$ and $ m \in \mathbb{Z} _{\geq 0}$ the following statements are equivalent;
\begin{itemize}
\item[(i)] $X \in \GF (Q) ^{\gorro} _m$,

\item[(ii)]  There is an exact  sequence   $ K \rightarrowtail L \twoheadrightarrow X $ in $\Rep (Q, R)$ which is  $\Hom _{Q} (-, \Flat(Q) ^{\gorro} _m \cap [\Flat(Q)  ^{\gorro} _m]^{\ortogonal})$-acyclic, with $K \in \Flat(Q) ^{\gorro} _m  $  and $L \in \Proj \GF (Q)$,

\item[(iii)]  $\Ext _{Q} ^1 (X, E) =0$ for all $E \in \Proj \GF (Q) ^{\ortogonal} \cap [\Flat (Q)  ^{\gorro} _{m} ] ^{\ortogonal }$,
\item[(iv)] There is an exact sequence  $ X \rightarrowtail F \twoheadrightarrow L$ in $\Rep (Q, R)$, with $F \in \Flat (Q)  ^{\gorro} _m$ and $L \in \Proj \GF (Q)$.
\end{itemize}
In consequence  the equality  $\GF (Q)  ^{\gorro} _m \cap \Proj \GF (Q) ^{\ortogonal } =\Flat (Q) ^{\gorro} _m $ is given.
\end{teo}

\begin{proof}
(i) $\Rightarrow$ (ii). We will use induction over $m$.  Indeed, if $m=0$ holds by Lemma \ref{Pie-inductivo}. Assume now that $m >0$. Since  $\Proj\GF (Q)$ is the left part of a complete cotorsion pair, then for $X \in \GF (Q) ^{\gorro} _{m}$ there is an exact sequence $ Y \rightarrowtail G \twoheadrightarrow X $ with $G \in \Proj\GF (Q)  \subseteq \GF (Q)  $. Since   $\GF (Q) $ satisfies the conditions of \cite[Proposition 2.1]{Aus}, we get $\Gfd _{Q} (Y) \leq \max \{\Gfd _{Q}(G) , \Gfd _{Q} (X)-1 \} \leq m-1$, thus by induction, there is an exact sequence  $ Y \rightarrowtail K \twoheadrightarrow G' $ with $K \in \Flat (Q) ^{\gorro} _{m-1}$  and $G' \in \Proj \GF (Q) $. Consider the following p.o. diagram

$$\xymatrix{ 
         Y _{} ^{} \ar@{^{(}->}[d]   \ar@{^{(}->}[r]  \ar@{}[dr] |{\textbf{po}}  & G  _{} \ar@{^{(}->}[d]   \ar@{>>}[r] & X _{}      \ar@{=}[d]   \\
  K ^{} \ar@{^{(}->}[r]  \ar@{>>}[d]  & L   \ar@{>>}[r]  \ar@{>>}[d] & X \\
    G'  \ar@{=}[r] & G'     &  }$$
since $\Proj\GF (Q)$  is closed by extensions and $G, G' \in  \Proj\GF (Q) $, then $L \in  \Proj\GF (Q) $. From this, there is an exact sequence $ L \rightarrowtail P \twoheadrightarrow L' $ with  $P \in \mathrm{Proj} (Q)$  y $L' \in   \Proj\GF (Q)$. Consider now the following p.o diagram  

$$\xymatrix{ 
         K _{} ^{}  \ar@{=}[d]  \ar@{^{(}->}[r]   & L  _{} \ar@{^{(}->}[d] \ar@{}[dr] |{\textbf{po}}   \ar@{>>}[r] & X  _{}   \ar@{^{(}->}[d]       \\
  K ^{} \ar@{^{(}->}[r]    &  P   \ar@{>>}[r]  \ar@{>>}[d] & H   \ar@{>>}[d]  \\
   &  L'  \ar@{=}[r] & L'     }$$
since  $K \in \Flat (Q) ^{\gorro} _{m-1} $ and $P \in \mathrm{Proj} (Q)  \subseteq \Flat (Q)$ from the exact sequence  $  K \rightarrowtail P \twoheadrightarrow H $, we have that  $H \in \Flat (Q)  ^{\gorro} _{m}$. For  $C \in \Flat (Q) ^{\gorro} _m \cap [\Flat (Q)  ^{\gorro} _m]^{\ortogonal}$ we can construct the following commutative diagram with exact rows  
$$\xymatrix{ 
         \Hom_Q (H, C)  \ar[d]   \ar@{^{(}->}[r]    & \Hom_Q (P, C) \ar[d]   \ar[r] & \Hom_Q (K, C)     \ar@{=}[d]   \ar[r] & \Ext ^1 _Q (H,C) \\
  \Hom_Q (X, C) \ar@{^{(}->}[r]  & \Hom_Q (L, C)   \ar[r]   & \Hom_Q (K, C)  & }$$
where $\Ext ^1 _Q (H,C) =0 $. Thus, we obtain the exact sequence $ K \rightarrowtail L \twoheadrightarrow X $ which is $\Hom _Q (- ,C)$-acyclic for all $C \in  \Flat (Q) ^{\gorro} _m \cap [\Flat (Q)  ^{\gorro} _m]^{\ortogonal}$.

(ii) $\Rightarrow$ (iii). Consider an exact sequence  $\gamma:  K \displaystyle{ \stackrel{f}{\rightarrowtail} } L  \twoheadrightarrow X $ with $K \in \Flat (Q) ^{\gorro} _m$ and $L \in \Proj \GF (Q)$, such that is $\Hom _{Q} (-, \Flat (Q) ^{\gorro} _m \cap [\Flat (Q)  ^{\gorro} _m]^{\ortogonal} )$-acyclic. Take $E \in \Proj \GF (Q) ^{\ortogonal} \cap [\Flat (Q) ^{\gorro} _{m} ] ^{\ortogonal }$, and apply $\Hom _{Q} (-, E)$ to $\gamma$ to obtain 
$$\Hom_Q  (L, E) \to \Hom_Q (K,E) \to \Ext^{1}_Q (M,E) \to  \Ext^{1} _Q (L,E) =0.$$ 
Thus, it is enough to prove that $\Hom _{Q} (f, E) : \Hom_Q  (L, E) \to \Hom_Q (K,E)$ is epic. To do so, let us consider a morphism $g : K \to E$.  Since $(\Flat (Q) ^{\gorro} _m , [\Flat (Q)  ^{\gorro} _m ]^{\ortogonal})$ is an hereditary and complete cotorsion pair in $\Rep (Q,R)$ by  \cite[Theorem 5.4 (2)]{Rachid26}, for $E$ there is an exact sequence $ \Ker (\pi) \rightarrowtail  F \displaystyle{ \stackrel{\pi}{\twoheadrightarrow} } E $, with $F \in \Flat (Q) ^{\gorro} _m$ and $\Ker (\pi) \in [\Flat (Q)  ^{\gorro} _m]^{\ortogonal}$. 
Since $g: K \to E$ is such that $K \in \Flat (Q) ^{\gorro} _{m}$ and $\pi$ is $ \Flat  (Q) ^{\gorro} _{m}$-precover, then there is  $h : K \to F$ such that $\pi h  = g$. On the other hand, since $\Ker (\pi) , E \in  [\Flat (Q)  ^{\gorro} _m]^{\ortogonal}$, then also $F \in  [\Flat (Q)  ^{\gorro} _m]^{\ortogonal}$. This implies that $F \in \Proj \GF (Q) ^{\ortogonal} \cap [\Flat (Q)  ^{\gorro} _{m} ] ^{\ortogonal }$ since from Remark \ref{RK1}, we know $\Flat (Q)  ^{\gorro} _m \subseteq \Proj \GF (Q)  ^{\ortogonal} $. Using the hypothesis we have that the morphism $\Hom _Q (f, F) : \Hom _Q (L, F) \to \Hom _Q (K,F) $ is epic, thus $h : K \to F$ can be written as $h = h´f$ with $h' : L \to F$. In this way the composition $\pi h' : L \to E$ is the morphism wanted. Therefore $\Ext ^1 _Q (X, E) =0$.

(iii) $\Rightarrow$ (iv). Since $(\Proj \GF (Q),  \Proj \GF  (Q)  ^{\ortogonal} )$ is a complete cotorsion pair, for $X \in \Rep (Q,R) $ there is an special $\Proj \GF(Q)  ^{\ortogonal} $-preenvelope
$$ X \rightarrowtail H \twoheadrightarrow N ,$$ 
with $H \in \Proj \GF (Q)   ^{\ortogonal} $ and $N \in \Proj \GF (Q)  $. By hypothesis for all $E \in \Proj \GF (Q)  ^{\ortogonal} \cap [\Flat (Q)  ^{\gorro} _{m} ] ^{\ortogonal }$ it is satisfied that $\Ext _Q ^1 (X, E) =0$, thus of the exact sequence
$$\Ext ^{1} _Q (N,E) \to \Ext ^1 _Q (H,E) \to \Ext^1 _Q (X,E) $$ 
we obtain $\Ext ^1 _Q (H,E) =0 $ for all $E \in \Proj \GF (Q) ^{\ortogonal} \cap [\Flat (Q)   ^{\gorro} _{m} ] ^{\ortogonal }$. Since from \cite[Theorem 5.4 (2)]{Rachid26}, the pair $(\Flat (Q)   ^{\gorro} _m , [\Flat  (Q)  ^{\gorro} _m ]^{\ortogonal})$ is an hereditary and complete cotorsion pair, for  $H$ there is an exact sequence
$ \Ker (\pi) \rightarrowtail  F_0 \displaystyle{ \stackrel{\pi}{\twoheadrightarrow} } H  $, with $F_0 \in \Flat (Q)   ^{\gorro} _{m}  \subseteq \Proj \GF (Q)   ^{\ortogonal}$ and $\Ker (\pi ) \in [\Flat (Q)   ^{\gorro} _{m} ] ^{\ortogonal}$. Since $\Proj \GF (Q)   ^{\ortogonal}$ is a thick class (in $\Rep (Q,R)$ by \cite[Theorem C]{Estrada21}), we obtain that $\Ker (\pi) \in \Proj \GF (Q)   ^{\ortogonal}$, so that $\Ker (\pi) \in \Proj \GF (Q)   ^{\ortogonal} \cap [\Flat (Q)    ^{\gorro} _{m} ] ^{\ortogonal}$. Finally from the fact that   $\Ext ^1 _Q (H,E) =0 $ for all $E \in \Proj \GF (Q)   ^{\ortogonal} \cap [\Flat (Q)   ^{\gorro} _{m} ] ^{\ortogonal }$, we can conclude that $H | F_0$, so that $H \in \Flat (Q)  ^{\gorro} _m$.

(iv) $\Rightarrow$ (i) Consider the exact sequence in  $ M \rightarrowtail F \twoheadrightarrow L $ in $\Rep (Q, R)$ with $F \in \Flat (Q) ^{\gorro} _m$ and $L \in \Proj \GF  (Q,R) $. Thus, there is an exact sequence by flat objects  $ F_m \rightarrowtail  \cdots \to F_0  \twoheadrightarrow F $, and we can construct the following  p.b diagram
 $$\xymatrix{ 
    {\dots} _{}  \ar[d]       & {\dots} _{} ^{}  \ar[d]  &    \\
         {F_0 '} _{}  \ar@{>>}[d]   \ar@{^{(}->}[r]  \ar@{}[dr] |{\textbf{pb}}  & {F_0} _{} ^{}  \ar@{>>}[d]   \ar@{>>}[r] & L _{}      \ar@{=}[d]   \\
  M  ^{} \ar@{^{(}->}[r]   & F   \ar@{>>}[r]   & L  }$$
since  $F_0 \in \Flat (Q)$ and $L \in \Proj \GF (Q)$ it follows  $F_0 ' \in \Proj \GF (Q) $, and by the previous diagram there is the exact sequence
$$ F_m \rightarrowtail  \cdots \to F_1 \to F_0 '  \twoheadrightarrow M  ,$$ 
from this $M \in \GF (Q) ^{\gorro} _{m}$.
\end{proof}

As we shall see below, points (iii) and (iv) in Theorem \ref{General-Gillespie} enable us to describe the right-hand side of the induced cotorsion pair by $\GF (Q)^{\gorro} _m$. Whilst the proof given above follows Rachid’s ideas in $\Modu (R)$ (see \cite{Rachid24})  is unclear whether a model structure arises from the induced cotorsion  pair in $\Rep (Q,R)$, since when $Q$ is right coherent and $R$ is also right coherent, only the existence of the cotorsion pair generated by $\GF (Q) ^{\gorro} _m$ is clear (see \cite[Theorem 5.11 (2)]{Rachid26}).  Therefore, the above result is of great importance. 
\begin{teo} \label{GF-model}
 Let $Q$ be a left rooted quiver, consider in  $\Rep (Q, R)$ the classes   $\Proj\GF (Q)$ and  $ \GF (Q)$, then the pair 
 $$( \GF (Q) ^{\gorro} _m, \Proj \GF (Q) ^{\ortogonal} \cap [\Flat (Q)  ^{\gorro} _{m} ] ^{\ortogonal })$$
  is a complete and hereditary cotorsion pair in $\Rep (Q, R)$, whit kernel $[\Flat (Q)  ^{\gorro} _{m} ]  \cap [\Flat (Q)  ^{\gorro} _{m} ] ^{\ortogonal } $.
  Furthermore, there exists an hereditary Hovey triple  
  $$(\GF (Q) ^{\gorro} _m , \Proj \GF (Q) ^{\perp} , [ \Flat (Q) ^{\gorro} _m ] ^{\perp} )$$
  in $\Rep (Q, R)$ and the homotopy category of its associated hereditary abelian model structure is equivalent to the quotient category
$$\GF (Q) ^{\gorro} _m \cap [ \Flat (Q) ^{\gorro} _m ] ^{\perp}  / \sim $$
where for two morphisms $f,g : X \to Y$, with $X, Y \in \GF (Q) ^{\gorro} _m \cap [ \Flat (Q) ^{\gorro} _m ] ^{\perp} $ one has that $f \sim g$ if, and only if, $f -g$ factors through a trivially bifibrant object (that is, an object in $\GF (Q) ^{\gorro} _m \cap \Proj \GF (Q) ^{\perp} \cap [ \Flat (Q) ^{\gorro} _m ] ^{\perp} = [  \Flat (Q) ^{\gorro} _m ] \cap [ \Flat (Q) ^{\gorro} _m ] ^{\perp}$).
\end{teo}
\begin{proof}
\begin{itemize}
\item[$\bullet$]   \underline{Orthogonality}: The equalities 
$$\GF (Q) ^{\gorro} _m = {^{\perp _1} (\Proj \GF (Q) ^{\ortogonal} \cap [\Flat (Q)  ^{\gorro} _{m}]^{\ortogonal } )} \mbox{  and  } [\GF (Q) ^{\gorro} _m ]^{\ortogonal _1} = \Proj \GF (Q) ^{\ortogonal} \cap [\Flat (Q)  ^{\gorro} _{m}] ^{\ortogonal } $$ follow from the previous Proposition \ref{General-Gillespie} and properties of orthogonal complements. 

\item[$\bullet$]  \underline{Hereditariness}: We need to show that $\Ext _{Q} ^{i} (X,E) = 0$ for every $X \in \GF(Q) ^{\gorro} _m$, $E \in \Proj \GF (Q) ^{\ortogonal} \cap [\Flat (Q)  ^{\gorro} _{m}] ^{\ortogonal } $  and $i \in \mathbb{Z} _{>0}$. Since $(\GF (Q), \GF (Q) ^{\perp})$ is an hereditary and complete cotorsion pair the class $\GF (Q) ^{\gorro} _m$ is closed under $\GF (Q)$-syzygies. Then by dimension shifting we have that $\Ext _Q ^{i+1} (X,E) \cong \Ext ^1 _{Q} (X_i , E)$ for every $X \in \GF (Q) ^{\gorro} _m$, $E \in \Proj \GF (Q) ^{\ortogonal} \cap [\Flat (Q)  ^{\gorro} _{m}] ^{\ortogonal } $, and $i \in \mathbb{Z} _{>0}$, where $X_i \in \GF (Q) ^{\gorro} _m$ is any $i$-th $\GF (Q)$-syzygy of $X$.

\item[$\bullet$]  \underline{Left completeness}: Consider $M \in \Rep(Q, R)$, we know from \cite[Theorem 5.4 (2)]{Rachid26}  that $(\Flat (Q)  ^{\gorro} _m, [\Flat (Q) ^{\gorro} _m] ^{\ortogonal} )$ is a perfect and hereditary cotorsion pair in $\Rep (Q,R)$ and from  \cite[Corollary 3.10]{Estrada21} the pair $(\GF (Q), \GF (Q)^{\ortogonal})$ is perfect and hereditary cotorsion pair in $\Rep (Q, R)$, thus for such  $M $ there is an exact sequence $ Y \rightarrowtail   X \twoheadrightarrow M $, with $X \in \GF (Q)$ and $Y \in \GF (Q) ^{\ortogonal}$. Also, for such $Y$ there exists an exact sequence $ Y \rightarrowtail  K \twoheadrightarrow L $ with $K \in  [\Flat (Q) ^{\gorro} _m] ^{\perp}$ and $L \in \Flat (Q) ^{\gorro} _m$, then we can consider the following p.o. diagram
$$\xymatrix{ 
         Y _{} ^{} \ar@{^{(}->}[d]   \ar@{^{(}->}[r]  \ar@{}[dr] |{\textbf{po}}  & X _{} \ar@{^{(}->}[d]   \ar@{>>}[r] & M _{}      \ar@{=}[d]   \\
  K ^{} \ar@{^{(}->}[r]  \ar@{>>}[d]  & T   \ar@{>>}[r]  \ar@{>>}[d] & M \\
    L  \ar@{=}[r] & L    &  }$$
    since $ X \rightarrowtail  T \twoheadrightarrow L $ is such that $X,L \in \GF (Q)^{\gorro} _m$ and the class  $\GF(Q) ^{\gorro} _m$ is closed by extensions, we get $T \in  \GF (Q)^{\gorro} _m$. Now, since $Y \in \GF (Q) ^{\ortogonal}\subseteq \Proj \GF (Q) ^{\ortogonal}$ and $L \in \Flat (Q) ^{\gorro} _m \subseteq \Proj \GF (Q) ^{\ortogonal}$, we obtain from the first column that $K \in \Proj \GF (Q) ^{\ortogonal}$, which implies $K \in \Proj \GF (Q) ^{\ortogonal} \cap [\Flat (Q)  ^{\gorro} _{m} ] ^{\ortogonal } $. Then, the exact sequence $ K \rightarrowtail  T \twoheadrightarrow  M $ implies that the cotorsion pair is left complete. 
    
    \item[$\bullet$]  \underline{Right completeness}: Since $\Rep (Q,R)$ is abelian category with enough injective objects, then for any  $M \in \Rep (Q,R)$ there is an exact sequence $ M \rightarrowtail  I \twoheadrightarrow C $, with $I$ an injective in  $\Rep (Q,R)$. By the left completeness, for $C \in \Rep (Q,R)$ there is an exact sequence $ K' \rightarrowtail X' \twoheadrightarrow C $, with $X' \in \GF (Q) ^{\gorro} _m$ and $K' \in \Proj \GF (Q) ^{\ortogonal} \cap [\Flat (Q)  ^{\gorro} _{m} ] ^{\ortogonal } $, then we can consider the following p.b. diagram
    $$\xymatrix{ 
   &  K' _{} \ar@{=}[r] \ar@{^{(}->}[d]   & K' _{}  \ar@{^{(}->}[d] \\
         M _{} ^{}  \ar@{=}[d]  \ar@{^{(}->}[r]   & Y  _{}  \ar@{>>}[d] \ar@{}[dr] |{\textbf{pb}}   \ar@{>>}[r] \ar@{>>}[d] & X'   _{}  \ar@{>>}[d]      \\
  M ^{} \ar@{^{(}->}[r]    &  I   \ar@{>>}[r]   & C       }$$
  since $K' \in \Proj \GF (Q) ^{\ortogonal} \cap [\Flat (Q)  ^{\gorro} _{m} ] ^{\ortogonal } $ and $I \in \Inj (\Rep(Q)) \subseteq \Proj \GF (Q) ^{\ortogonal} \cap [\Flat (Q)  ^{\gorro} _{m} ] ^{\ortogonal } $ an injective in $\Rep (Q, R)$. One gets $Y' \in  \Proj \GF (Q) ^{\ortogonal} \cap [\Flat (Q)  ^{\gorro} _{m} ] ^{\ortogonal } $, hence $ M \rightarrowtail  Y \twoheadrightarrow X' $ works. 
  
 \item[$\bullet$]  \underline{About the Hovey triple}: From \cite[Theorem 5.4 ((2)]{Rachid26} the pair $(\Flat (Q) ^{\gorro} _m, [\Flat (Q) ^{\gorro} _m]^{\perp})$
is a perfect and hereditary cotorsion pair in $\Rep (Q, R)$, thus both pairs 
$$( \GF (Q) ^{\gorro} _m, \Proj \GF (Q) ^{\ortogonal} \cap [\Flat (Q)  ^{\gorro} _{m} ] ^{\ortogonal }) \mbox{ and } (\Flat (Q) ^{\gorro} _m, [\Flat (Q) ^{\gorro} _m]^{\perp})$$
are compatible by the equality $\Flat (Q) ^{\gorro} _m = [ \GF (Q) ] ^{\gorro} _m \cap \Proj \GF (Q) ^{\ortogonal }$ from Theorem \ref{General-Gillespie} (iv), and the fact that $\Proj \GF (Q) ^{\ortogonal}$ is thick in $\Rep (Q,R)$ by \cite[Theorem C]{Estrada21}.
    \end{itemize}
\end{proof}

Applying \cite[Theorem B]{Estrada21} to the Hovey triple $(\mathcal{PGF},  \mathcal{PGF}^{\perp} , \Modu(R) )$ given in  \cite[Section 4]{Stovi}, we get 
$$(\Phi (\mathcal{PGF}), \Rep (Q,\mathcal{PGF}^{\perp} ), \Rep (Q, R))$$
which can be expressed as 
$$(\Proj \GF (Q), \Proj \GF (Q) ^{\perp}, \mathrm{Proj} (Q) ^{\perp}),$$
since in \cite[Corollary 3.14]{Estrada21} is proved $\Phi (\mathcal{PGF}) = \Proj \GF (Q)$, $\Rep (Q,\mathcal{PGF}^{\perp} ) = \Proj \GF (Q) ^{\perp} $ and $\mathrm{Proj} (Q) = \Phi (\mathcal{P} (R)) $, where $\mathcal{P} (R)$ denotes the class of projective $R$-modules. 
To date, the author is unaware of the conditions under which  the class $\mathrm{Proj} (Q) ^{\gorro} _m$ of representations of finite projective dimension at most $m$, is the left part of an hereditary and complete cotorsion pair.  We currently know from \cite[Lemma 1.7]{Estrada21} that  the pair $[\Phi ( \mathcal{P}  (R)  ^{\gorro} _m),  \Rep (Q, (\mathcal{P} (R) ^{\gorro} _m) ^{\perp})]$ is an hereditary and complete cotorsion pair in $\Rep (Q, R)$. In the case that $(\mathrm{Proj} (Q) ^{\gorro} _m, (\mathrm{Proj} (Q) ^{\gorro} _m)^{\perp})$ let it be, in fact an hereditary and complete cotorsion pair, we can obtain a model structure from $\Proj \GF (Q) ^{\gorro} _m$ in the category $\Rep (Q,R)$ using a strategy similar to that employed for $\GF (Q) ^{\gorro} _m$. We present such result as follows. 

\begin{teo} \label{General-Projective}
Let $Q$   be a left rooted quiver and $ m \in \mathbb{Z} _{\geq 0}$. For $X\in  \Rep (Q,R)$  consider the following statements;
\begin{itemize}
\item[(i)] $ X \in \Proj \GF (Q) ^{\gorro} _m$,

\item[(ii)]  There is an exact  sequence   $ K \rightarrowtail L \twoheadrightarrow X $ in $\Rep (Q, R)$ which is  $\Hom _{Q} (-, \mathrm{Proj} (Q) ^{\gorro} _m]^{\ortogonal})$-acyclic, with $K \in \mathrm{Proj} (Q)  ^{\gorro} _{m-1}  $  and $L \in \Proj \GF (Q)$, (if $m =0$, then $K=0$)
\item[(iii)]  $\Ext _{Q} ^1 (X, E) =0$ for all $E \in [\mathrm{Proj}(Q)^{\gorro} _m  ]^{\ortogonal} \cap \Proj \GF (Q) ^{\ortogonal }$,
\item[(iv)] There is an exact sequence  $ X \rightarrowtail F \twoheadrightarrow L$ in $\Rep (Q, R)$, with $F \in \mathrm{Proj} (Q) ^{\gorro} _m$ and $L \in \Proj \GF (Q)$.
\end{itemize}
Then $ \mathrm{(iv)} \Rightarrow \mathrm{(i)} \Rightarrow \mathrm{(ii)}  \Rightarrow \mathrm{(iii)}$. Furthermore if   $(\mathrm{Proj} (Q)^{\gorro} _m, (\mathrm{Proj} (Q) ^{\gorro} _m)^{\perp})$ is an hereditary and complete cotorsion pair in $\Rep (Q, R)$, the also $\mathrm{(iii)} \Rightarrow \mathrm{(iv)}$, thus all statements are equivalent. In consequence  the equality  $ \Proj \GF (Q) ^{\gorro} _m \cap \Proj\GF (Q) ^{\perp} = \mathrm{Proj} (Q) ^{\gorro} _m$ is given.
\end{teo}
\begin{proof}
 (iv) $\Rightarrow$ (i). Assume that there is an exact sequence  $ X \rightarrowtail F \twoheadrightarrow L$ in $\Rep (Q, R)$, with $F \in \mathrm{Proj} (Q) ^{\gorro} _m$ and $L \in \Proj \GF (Q)$. For $F \in \mathrm{Proj} (Q) ^{\gorro} _m \subseteq \Proj \GF(Q) ^{\gorro} _{m}$ there is an exact sequence $G \in \Proj \GF (Q)$ and $K \in \Proj \GF(Q) ^{\gorro} _{m-1}$, thus we can consider the following p.b. diagram
  $$\xymatrix{ 
    K'  _{}  \ar@{^{(}->}[d]    \ar@{=}[r]   & K'  _{}   \ar@{^{(}->}[d]  &    \\
         {T} ^{}  \ar@{>>}[d]   \ar@{^{(}->}[r]  \ar@{}[dr] |{\textbf{pb}}  & {G} _{} ^{}  \ar@{>>}[d]   \ar@{>>}[r] & L _{}      \ar@{=}[d]   \\
  X  ^{} \ar@{^{(}->}[r]   & F   \ar@{>>}[r]   & L  }$$
since $ \Proj \GF(Q) $ is closed by kernels of epimorphisms then $G, L \in  \Proj \GF(Q)$  implies  $T \in \Proj \GF(Q)$, thus the left column give us $X \in \Proj \GF(Q) ^{\gorro} _m$.

 (i) $\Rightarrow$ (ii). Assume that $ X \in \Proj \GF (Q) ^{\gorro} _m$. The case $m =0$ is immediate. Assume that $m > 0 $, from \cite[Corollary 3.14]{Estrada21} the class $\mathrm{Proj} (Q)$ is a relative cogenerator for $\Proj \GF (Q )$, then from \cite[Theorem 2.8 (a)]{BMS} we get an exact sequence  
 $ K \rightarrowtail G \twoheadrightarrow  X$ with $G \in \Proj \GF (Q)$ and $K \in  \mathrm{Proj} (Q) ^{\gorro} _{m-1} $. Now we will prove that such sequence is 
 $\Hom _{Q} (-, [ \mathrm{Proj} (Q) ^{\gorro} _m]^{\ortogonal})$-acyclic. Since $G \in \Proj \GF (Q)$, there is an exact sequence $G \rightarrowtail P \twoheadrightarrow L $ with $P \in \mathrm{Proj} (Q)$ and $L \in \Proj \GF (Q)$, we can consider the following p.o. diagram 
 $$\xymatrix{ 
         K _{} ^{}  \ar@{=}[d]  \ar@{^{(}->}[r]   & G  _{} \ar@{^{(}->}[d] \ar@{}[dr] |{\textbf{po}}   \ar@{>>}[r] & X  _{}   \ar@{^{(}->}[d]       \\
  K ^{} \ar@{^{(}->}[r]    &  P   \ar@{>>}[r]  \ar@{>>}[d] & H   \ar@{>>}[d]  \\
   &  L  \ar@{=}[r] & L   }$$
   
   from the middle row we get $H \in \mathrm{Proj} (Q) ^{\gorro} _m $. Now for $E \in [\mathrm{Proj} (Q) ^{\gorro} _m]^{\perp} $ we can construct  following commutative diagram with exact rows  
$$\xymatrix{ 
         \Hom_Q (H, E)  \ar[d]   \ar@{^{(}->}[r]    & \Hom_Q (P, E) \ar[d]   \ar[r] & \Hom_Q (K, E)     \ar@{=}[d]   \ar[r] & \Ext ^1 _Q (H,E) \\
  \Hom_Q (X, E) \ar@{^{(}->}[r]  & \Hom_Q (G, E)   \ar[r]   & \Hom_Q (K, E)  & }$$
  where $\Ext ^1 _{Q} (H ,E) =0$, since $H \in \mathrm{Proj} (Q) ^{\gorro} _m $ and $E \in [\mathrm{Proj} (Q) ^{\gorro} _m]^{\perp} $. Then the morphism $ \Hom_Q (G, E) \to \Hom_Q (K, E)$ is surjective.
  
  (ii) $\Rightarrow$ (iii). Suppose that $K \stackrel{f}{\rightarrowtail} L \twoheadrightarrow X $ is an exact sequence  $\Hom _{Q} (-, [\mathrm{Proj} (Q) ^{\gorro} _m]^{\ortogonal})$-acyclic, with $K \in \mathrm{Proj} (Q)  ^{\gorro} _{m-1}  $  and $L \in \Proj \GF (Q)$. Take  $E \in [\mathrm{Proj}(Q)^{\gorro} _m  ]^{\ortogonal} \cap \Proj \GF (Q) ^{\ortogonal }$, for such representation we have that $\Ext ^{1} _{Q} (G, E) =0$, thus the following sequence is exact 
  $$\Hom _Q (G,E)  \stackrel{(f,E)}{\longrightarrow} \Hom _Q (K,E) \to \Ext ^1 _{Q} (X,E) \to 0$$
  since $\Hom _Q (f, E)$ is surjective, we conclude that $\Ext ^1 _Q (X, E) =0$.
  
  (iii) $\Rightarrow$ (iv). Suppose $\Ext ^1 _Q (X, E) =0 $ for all $E \in [\mathrm{Proj}(Q)^{\gorro} _m  ]^{\ortogonal} \cap \Proj \GF (Q) ^{\ortogonal }$, from \cite[Corollary 3.14]{Estrada21} the pair $(\Proj \GF (Q), \Proj \GF (Q)^{\perp})$ is an hereditary and complete cotorsion pair in $\Rep (Q, R)$, thus there is an exact sequence $X  \rightarrowtail L \twoheadrightarrow N $, with $L \in \Proj \GF (Q)^{\perp}$ and $N \in \Proj \GF (Q)$. Since $\Ext ^1 _Q (N, E) =0 $ for all $E  \in [\mathrm{Proj}(Q)^{\gorro} _m  ]^{\ortogonal} \cap \Proj \GF (Q) ^{\ortogonal }$, it follows that $\Ext ^1 _{Q} (L,E) =0$  for all $E  \in [\mathrm{Proj}(Q)^{\gorro} _m  ]^{\ortogonal} \cap \Proj \GF (Q) ^{\ortogonal }$, we will refer to this fact later on. 
  
  Since $(\mathrm{Proj} (Q)^{\gorro} _m, (\mathrm{Proj} (Q) ^{\gorro} _m)^{\perp})$ is an hereditary and complete cotorsion pair, then for $L \in \Proj \GF (Q)^{\perp}$ there is an exact sequence $\gamma : K  \rightarrowtail P \twoheadrightarrow L $ with $P \in \mathrm{Proj}   (Q) ^{\gorro} _m$ and $(\mathrm{Proj}   (Q) ^{\gorro} _m)^{\perp}$, from \cite[Corollary 3.14]{Estrada21}, $\mathrm{Proj}   (Q)  \subseteq \Proj  \GF (Q) ^{\perp}$, then by shift dimension $\mathrm{Proj}   (Q) ^{\gorro} _m \subseteq \Proj \GF (Q) ^{\perp}$, this implies that $P, L \in \Proj \GF (Q) ^{\perp}$, since such perpendicular class is thick we obtain $K \in \Proj \GF (Q) ^{\perp}$,  hence also $K \in [\mathrm{Proj}   (Q) ^{\gorro} _m]^{\perp} \cap \Proj \GF (Q) ^{\perp}$. Therefore, based on what was demonstrated in the previous paragraph  $\Ext _Q ^1 (L, K) =0$, that is $\gamma$ splits and then $L \in \mathrm{Proj}   (Q) ^{\gorro} _m$.
  \end{proof}
The reader can see that the arguments given in  the proof of Theorem \ref{GF-model} can be adapted to give a proof of the following, we have therefore omitted to provide a proof. 
  
\begin{teo}
 Let $Q$ be a left rooted quiver and consider in  $\Rep (Q, R)$ the class   $\Proj\GF (Q)$. If the pair  $(\mathrm{Proj} (Q)^{\gorro} _m, (\mathrm{Proj} (Q) ^{\gorro} _m)^{\perp})$ is an hereditary and complete cotorsion pair in $\Rep (Q, R)$, then the pair 
 $$( \Proj \GF (Q) ^{\gorro} _m, [\mathrm{Proj} (Q)  ^{\gorro} _{m} ] ^{\ortogonal } \cap \Proj \GF (Q) ^{\ortogonal}  )$$
  is a complete and hereditary cotorsion pair in $\Rep (Q, R)$, whit kernel $[\mathrm{Proj} (Q)  ^{\gorro} _{m} ]  \cap [\mathrm{Proj} (Q)  ^{\gorro} _{m} ] ^{\ortogonal } $.
  Furthermore, there exists an hereditary Hovey triple  
  $$(\Proj \GF (Q) ^{\gorro} _m , \Proj \GF (Q) ^{\perp} , [ \mathrm{Proj} (Q) ^{\gorro} _m ] ^{\perp} )$$
  in $\Rep (Q, R)$ and the homotopy category of its associated hereditary abelian model structure is equivalent to the quotient category
$$\Proj \GF (Q) ^{\gorro} _m \cap [ \mathrm{Proj} (Q) ^{\gorro} _m ] ^{\perp}  / \sim $$
where for two morphisms $f,g : X \to Y$, with $X, Y \in \Proj \GF (Q) ^{\gorro} _m \cap [ \mathrm{Proj} (Q) ^{\gorro} _m ] ^{\perp} $ one has that $f \sim g$ if, and only if, $f -g$ factors through a trivially bifibrant object (that is, an object in $\Proj \GF (Q) ^{\gorro} _m \cap \Proj \GF (Q) ^{\perp} \cap [ \mathrm{Proj} (Q) ^{\gorro} _m ] ^{\perp} = [  \mathrm{Proj} (Q) ^{\gorro} _m ] \cap [ \mathrm{Proj}  (Q) ^{\gorro} _m ] ^{\perp}$).
\end{teo}

\bigskip 

\textbf{Acknowledgements} The author want to thank professor Raymundo Bautista (Centro de Ciencias Matemáticas - Universidad Nacional Autónoma de México) for several helpful discussions on the results of this article.\\

\textbf{Funding} The author was fully supported by a CONAHCyT (actually renamed SECIHTI)  posdoctoral fellowship CVU 443002, managed by the Universidad Michoacana de San Nicolas de Hidalgo at the Centro de Ciencias Matemáticas, UNAM.





\end{document}